\documentclass[11pt]{article}
\usepackage[a4paper,margin=25mm]{geometry}
\usepackage{amsmath,amssymb,amsthm,mathtools}
\usepackage{enumitem}
\usepackage[colorlinks=true,linkcolor=blue,urlcolor=blue]{hyperref}
\usepackage{microtype}
\usepackage{tikz}
\usepackage{float}
\usepackage{flafter}
\usetikzlibrary{arrows.meta,decorations.pathreplacing}
\definecolor{figteal}{HTML}{0072B2}
\definecolor{fignavy}{HTML}{D55E00}
\definecolor{figochre}{HTML}{000000}
\tikzset{
  mechanism/.style={font=\small,>=Stealth,line cap=round,line join=round},
  mechanism axis/.style={black!65,line width=.45pt,->},
  mechanism brace/.style={decorate,decoration={brace,amplitude=4pt},line width=.5pt}
}

\allowdisplaybreaks[2]
\newtheorem{proposition}{Proposition}[section]
\newtheorem{lemma}[proposition]{Lemma}
\newtheorem{remark}[proposition]{Remark}
\newtheorem{theorem}[proposition]{Theorem}

\theoremstyle{definition}
\newtheorem{definition}[proposition]{Definition}
\newtheorem{construction}[proposition]{Construction}
\theoremstyle{plain}
\newcommand{\R}{\mathbb R}
\newcommand{\E}{\mathcal E}
\newcommand{\dd}{\mathrm d}
\title{Orbital Stability of Peakons for the $b$-Family of Equations}

\author{%
\begin{tabular}{@{}c@{}}
\textbf{Yonghong Chen} \qquad \textbf{Zhijun Qiao}\thanks{Corresponding author: Zhijun Qiao (\href{mailto:zhijun.qiao@utrgv.edu}{zhijun.qiao@utrgv.edu}).}\\[0.45em]
{\small School of Mathematical and Statistical Sciences}\\
{\small The University of Texas Rio Grande Valley}\\
{\small 1201 West University Drive, Edinburg, TX 78539, USA}
\end{tabular}%
}
\date{\today}

\begin{document}
\thispagestyle{empty}

\maketitle

\begin{abstract}
In 2003, Holm and Staley observed that peakons in the $b$-family of equations are numerically stable for $b>1$. By introducing and estimating one-sided moments, we prove orbital stability in $H^1(\R)\cap L^1(\R)$ for initial data whose momentum is a finite measure of the same sign as the peakon. If the perturbation does not increase the total variation of the momentum, the same conclusion follows from smallness in $H^1(\R)$ alone.
\end{abstract}

\begin{quote}
\small\textbf{Keywords.} Peakons, orbital stability, $b$-family of equations, one-sided moments.
\par\noindent\textbf{2020 Mathematics Subject Classification.} Primary 35B35, Secondary 35C08.
\end{quote}


\section{Introduction}

Orbital stability of peakons was first proved by Constantin and Strauss for the Camassa--Holm (CH) equation in $H^1(\R)$~\cite{CS00}. Constantin and Molinet~\cite{CM01} subsequently gave a variational proof of the orbital stability of CH peakons. Later, Lin and Liu~\cite{LL09} proved orbital stability of peakons for the Degasperis--Procesi (DP) equation in a norm equivalent to the $L^2(\R)$ norm, assuming sufficiently regular initial data with finite nonnegative momentum. These two equations are the only integrable members of the $b$-family
\begin{equation}\label{eq:b-family-pde}
  m_t + u m_x + b u_x m = 0, \qquad m = u-u_{xx},
\end{equation}
corresponding to $b=2$ and $b=3$, respectively~\cite{HH05,MN02}. Both the CH and DP equations are bi-Hamiltonian and possess infinitely
many conservation laws~\cite{CH93,HW03}. For $b>1$, Hone and Wang~\cite{HW03} showed that
the only nonzero constant-coefficient differential operators
compatible with the nonlocal Hamiltonian operator
\[
  \mathcal B_b
  :=m^{1-1/b}\,\partial_x\,m^{1/b}
    (\partial_x-\partial_x^3)^{-1}
    m^{1/b}\,\partial_x\,m^{1-1/b}
\]
are, up to a nonzero constant factor,
\[
  \mathcal J_b=
  \begin{cases}
    \partial_x(\partial_x^2-1), & b=2,\\[2mm]
    \partial_x(\partial_x^2-1)(\partial_x^2-4), & b=3.
  \end{cases}
\]
Thanks to conservation laws, orbital stability of peakons has been established for several other equations, including the Novikov equation~\cite{LLQ14}, the modified CH equation~\cite{QLL13}, the generalized modified CH equation~\cite{GLLQ19}, and the quartic CH equation~\cite{CDQ22}.

Let $q_j$ and $p_j>0$ denote the position and amplitude of the $j$th peakon, with $q_1<\cdots<q_N$.
For the DP $N$-peakon system, Lundmark and
Szmigielski~\cite{LS05} derived explicit formulas for
$N$ functionally independent invariants. We generalize their formulas to the $b$-family with $b>1$ by defining
\[
  \sigma_k
  := \sum_{1\le i_1<\cdots<i_k\le N}
     \left(\prod_{\ell=1}^{k} p_{i_\ell}\right)
     \prod_{\ell=1}^{k-1}
     \left(1-e^{q_{i_\ell}-q_{i_{\ell+1}}}\right)^{b-1},
  \qquad 1\le k\le N.
\]
For $b=2$ and $1\le k\le N$, $\sigma_k$ coincides with the $k$th
elementary symmetric polynomial in the eigenvalues of the CH peakon
Lax matrix $L$ given in~\cite{CHH94} by
\[
  L_{ij}=p_j e^{-|q_i-q_j|/2},
  \qquad \det(I_N+\zeta L)=1+\sum_{k=1}^N \sigma_k\zeta^k.
\]
In 2003, Degasperis, Holm and Hone~\cite{DHH03} introduced the quantity
\begin{equation}\label{eq:dhh-quadratic}
  \frac12\sum_{i,j=1}^{N}p_i p_j
  \left[1-\left(1-e^{-|q_i-q_j|}\right)^{b-1}\right]
  =\frac12\sigma_1^2-\sigma_2.
\end{equation}
For $b=2$ and $b=3$, this quantity is conserved for every $N$. For other values
of $b>1$, it is conserved when $N=2$ but appears to vary in general when $N\ge3$. Nevertheless, Degasperis et al. suggested that the integrability of the two-peakon dynamics may induce remarkable stability properties for the peakons even in the non-integrable regime. Indeed, the numerical simulations of Holm and Staley~\cite{HS03} suggest that peakons are stable for $b>1$ but unstable for $b<1$.

Other aspects of stability have also been studied for the \(b\)-family. Orbital stability of periodic peakons in $H^1(\mathbb T)$ was proved by Lenells~\cite{Len04} for the CH equation and by Chen, Lenells and Liu~\cite{CLL13} for the $\mu$-Camassa--Holm equation. On the real line, Lafortune and Pelinovsky~\cite{LP22spec} proved that peakons are spectrally unstable in an \(L^2(\mathbb R)\) formulation of the linearized equation. For a restricted class of perturbations, Charalampidis, Parker, Kevrekidis and Lafortune~\cite[Theorem~2.1]{CPKL23} showed that the linearization about a peakon has eigenvalues with positive real part when \(b<1\). In a larger class of perturbations, they obtained the same conclusion for \(b<2\). For smooth solitary waves on a nonzero constant background, Lafortune and Pelinovsky~\cite{LP22smooth} derived an orbital stability criterion and verified it analytically in the CH and DP cases. Subsequently, Long and Liu~\cite{LL23} verified the criterion for every $b>1$. 

Martel and Merle~\cite{MM01,MM08} developed a rigidity approach to the asymptotic stability of solitary waves for generalized KdV equations. Compactness and localized monotonicity estimates give a limiting solution that stays close to a solitary wave and remains spatially localized uniformly in time in a moving frame. The Liouville property then implies that this limiting solution is itself a solitary wave. Molinet~\cite{Mol18,Mol19} adapted this approach to prove asymptotic stability of CH and DP peakons under small perturbations in $H^1(\R)$ and $L^2(\R)$, respectively, within the class
\[
  Y_+:=\bigl\{f\in H^1(\R)\mid (1-\partial_x^2)f\in\mathcal M_+(\R)\bigr\},
\]
where $\mathcal M_+(\R)$ denotes the set of finite nonnegative Radon measures. Constantin and Molinet~\cite{CM00} proved that every initial datum in $Y_+$ gives rise to a unique global weak solution of the CH equation. Escher and Yin~\cite{EY08} extended this result to every $b\in\R$. For peakons, equation~\eqref{eq:b-family-pde} is to be understood through its nonlocal form
\[
  u_t+\partial_x\left[
    \frac{u^2}{2}+(1-\partial_x^2)^{-1}
    \left(\frac b2 u^2+\frac{3-b}{2}u_x^2\right)
  \right]=0
\]
in the sense of distributions.

In this paper, we view peakon dynamics from the perspective of the labels. In the $b$-family with $b>1$, positive peakons never collide and their spatial ordering is preserved \cite{Lundmark07}. In fact, this is a feature they share with car-following models without overtaking \cite[Sec.~3.1]{Whitham74}.
Amplitude is transferred from smaller to larger labels in the sense that, for each fixed $c<N$, the sum $\sum_{j>c}p_j(t)$ is nondecreasing in time (see Lemma~\ref{lem:amplitude-transfer}).

The difficulty is to control $\sigma_2(t)$ in terms of $\sigma_2(0)$ uniformly in $N$ even when the quantity in~\eqref{eq:dhh-quadratic} is not conserved. More precisely, for every $b>1$, we prove that every positive $N$-peakon solution satisfies
\[
  \sigma_2(t)\le C_b\,\sigma_2(0)\qquad\text{for all }t\ge0,
\]
where $C_b$ depends only on $b$. Roughly speaking, $\sigma_2(t)$ measures how far the multipeakon is from the translation orbit $\{\sigma_1 \varphi(\cdot-y):y\in\R\}$ at time $t$, where $\varphi(x)=e^{-|x|}$. 

\begin{definition}\label{def:moments}
For $1\le c\le N$, the \emph{right moment} and the \emph{left moment} about $c$ are defined by
\[
  M_c^{\mathrm R}:=\sum_{j>c}p_j z_{cj}^{b-1},
  \qquad
  M_c^{\mathrm L}:=\sum_{i<c}p_i z_{ic}^{b-1},
\]
where $z_{ij}:=1-e^{-|q_i-q_j|}$.
\end{definition}

\begin{remark}
By the definition of $\sigma_2$, we have
\[
  \sigma_2
  =\sum_{1\le i<j\le N}p_i p_j z_{ij}^{b-1}
  =\sum_{c=1}^N p_c M_c^{\mathrm R}
  =\sum_{c=1}^N p_c M_c^{\mathrm L}.
\]
For every label $c$, since $z_{ij}\le z_{ic}+z_{jc}$,
we obtain by symmetry
\[
  \sigma_2
  =\frac12\sum_{1\le i,j\le N}p_i p_j z_{ij}^{b-1}
  \lesssim_b \sum_{i,j}p_i p_j z_{ic}^{b-1}
  =\sigma_1\bigl(M_c^{\mathrm L}+M_c^{\mathrm R}\bigr).
\]
\end{remark}

\begin{proposition}\label{prop:left}
For each fixed label $c$, the left moment $M_c^{\mathrm L}(t)$ is nonincreasing in time, and the right moment $M_c^{\mathrm R}(t)$ is nondecreasing in time.
\end{proposition}

Thus the initial bound $M_c^{\mathrm L}(0)\le C\,\sigma_2(0)$ ensures that $M_c^{\mathrm L}(t)\le C\,\sigma_2(0)$ for all $t\ge0$. However, if $c<N$, it is impossible to bound $M_c^{\mathrm R}(t)$ by $\sigma_2(0)$ up to a constant depending only on $b$.  

Yet the miracle is that when $\sigma_1=1$, we can choose a nondecreasing label $c(t)$ so that
\[
  M_{c(t)}^{\mathrm L}(t)+M_{c(t)}^{\mathrm R}(t)
  \lesssim_b \sigma_2(0).
\]
Combining Molinet's continuous dependence result~\cite[Proposition~2.2]{Mol19} with stability estimate for positive $N$-peakon solutions, which is uniform in $N$, we obtain the following theorem by approximation.
Here we equip $H^1(\R)\cap L^1(\R)$ with the norm $\|f\|_{H^1\cap L^1}:=\|f\|_{H^1}+\|f\|_{L^1}$.
\begin{theorem}\label{thm:positive-momentum}
Let $b>1$ and $a\in\R$. Let $u$ be the global solution of the $b$-family equation~\eqref{eq:b-family-pde} with initial data $u_0\in H^1(\R)$ such that $m_0:=(1-\partial_x^2)u_0$ is a finite Radon measure of one sign satisfying $a\,m_0\ge0$. For every $\varepsilon>0$ there exists $\delta= \delta(a,b,\varepsilon)>0$ such that if
\[
  \|u_0-a\varphi\|_{H^1\cap L^1}<\delta,
\]
then
\[
  \|u(t,\cdot)-a\varphi(\cdot-x_*)\|_{H^1\cap L^1}<\varepsilon
  \qquad(t\ge0),
\]
where $x_*$ is any maximizer of $|u(t,\cdot)|$.

Moreover, if $|m_0|(\R)\le 2|a|$, the same $H^1\cap L^1$ estimate holds under the weaker assumption
\[
  \|u_0-a\varphi\|_{H^1}<\delta.
\]
\end{theorem}

\section{The center, moving boundary, and reference peakon}

Without loss of generality, we assume that \(  \sigma_1=\sum_{j=1}^N p_j=1\) throughout Sections~2 and~3. For the rest of the paper, we set $\alpha=b-1$. A positive $N$-peakon solution has the form
\[
  u(t,x)=\sum_{j=1}^N p_j(t)e^{-|x-q_j(t)|},
\]
where $p_j$ and $q_j$ satisfy the $b$-family peakon system
\begin{equation}\label{bfamilyODE}
\begin{cases}
\displaystyle
\dot q_j=\sum_{k=1}^{N}p_k\E_{jk},\\[1ex]
\displaystyle
\dot p_j= \alpha \sum_{k=1}^{N}
\operatorname{sgn}(q_j-q_k) p_jp_k \E_{jk},
\end{cases}
\qquad j=1,\ldots,N,
\end{equation}
where $\E_{ij}:=e^{-|q_i-q_j|}$ and $q_j(t)$ and $p_j(t)$ denote the position and amplitude of the $j$th peakon, respectively, with $q_1<\cdots<q_N$ and $p_j>0$.

\begin{lemma}\label{lem:amplitude-transfer}
For each fixed label $1\le c\le N$, we have
\begin{equation}\label{eq:cut-flux}
\begin{aligned}
  \frac{\dd}{\dd t}\sum_{j>c}p_j
  &=\alpha\sum_{i\le c<j}p_ip_j\E_{ij}\\
  &=\alpha\left(\sum_{i\le c}p_i\E_{ic}\right)
           \left(\sum_{j>c}p_j\E_{cj}\right)\ge0.
\end{aligned}
\end{equation}
\end{lemma}

\begin{proof}
When we sum the amplitude equations in~\eqref{bfamilyODE} over $j>c$, the terms with both labels greater than $c$ cancel in pairs. The second equality follows from $\E_{ij}=\E_{ic}\E_{cj}$ for $i\le c<j$.
\end{proof}

Kink-shaped weights have been used in the stability analysis of solitary waves (see, e.g.,~\cite{BK15,MM08}). Here we use the kink profile in~\cite{XQ13} to define the center of a positive multipeakon.
We take the profile
\[
 K(r): =\operatorname{sgn}(r)(1-e^{-|r|})\qquad \emph{and}\qquad U(t,y):=\sum_{j=1}^N p_j(t)K(y-q_j(t)).
\]
Then the unique zero of $U(t,\cdot)$ defines the center $\xi(t)$ of the multipeakon, with
\[
 \int_{-\infty}^{\xi(t)} u(t,x)\,\dd x
 =\int_{\xi(t)}^{\infty} u(t,x)\,\dd x.
\]

\begin{lemma}[Concentration estimate]\label{lem:centre-concentration}
 For every $t\ge0$ and every $\rho>0$,
\[
  \sum_{|\xi(t)-q_j(t)|\le\rho}p_j(t)
  \ge 1-\frac{4\Delta(t)}{1-e^{-\rho}},
\]
where $\Delta(t):=\sum_{1\le i<j\le N}p_i(t)p_j(t)z_{ij}(t)$.
\end{lemma}

\begin{proof}
Fix $t$ and let $x_*$ be any maximizer of $u$. Then
\[
 1-u(x_*)\le\sum_j p_j(1-u(q_j))=2\sum_{i<j}p_ip_jz_{ij}=2\Delta.
\]
Let $J$ be the interval with endpoints $x_*$ and $\xi$. Since $|K(r)|=1-e^{-|r|}$ and $\partial_yU=u$,
\[
 \int_J u(x)\,\dd x=|U(x_*)|\le 1-u(x_*)\le 2\Delta.
\]
As $|u_x|\le u$ almost everywhere, $u(y)\ge u(x_*)-\int_J u\ge1-4\Delta$ for every $y\in J$. It turns out,
\[
 (1-e^{-\rho})\sum_{|\xi-q_j|>\rho}p_j
 \le\sum_j p_j(1-e^{-|\xi-q_j|})=1-u(\xi)\le4\Delta.
\]
\end{proof}

\begin{lemma}\label{lem:center}
Let $\alpha>0$ and let $I$ be an interval. If $\sup_{t\in I}\Delta(t)<1/6$,
then for each $t\in I$ and every maximizer $x_*$ of $u(t,\cdot)$,
\[
 |\xi(t)-x_*|
 \le\frac{2\Delta(t)}{1-4\Delta(t)}<1.
\]
The center moves to the right with speed satisfying
\[
 1-\frac{2\Delta(t)}{1-4\Delta(t)}
 \le\dot\xi(t)
 \le1+\frac{\alpha}{1-4\Delta(t)}.
\]
\end{lemma}

\begin{proof}
Fix $t\in I$. The bounds on $J$ in the preceding proof give
\[
 (1-4\Delta)|\xi-x_*|\le\int_J u(x)\,\dd x\le2\Delta.
\]
Since $\Delta<1/6$, this gives $|\xi-x_*|<1$. Hence
\begin{equation}\label{eq:radius-two-concentration}
 \sum_{|q_j-\xi|>2}p_j\le\sum_{|q_j-x_*|>1}p_j
 \le\frac{1-u(x_*)}{1-e^{-1}}\le4\Delta.
\end{equation}
Since $\partial_y U(t,\xi(t))=u(t,\xi(t))>0$, the implicit function theorem gives $\xi\in C^1$. Differentiating $U(t,\xi(t))=0$ and using the peakon system \eqref{bfamilyODE}, we obtain
\[
 u(\xi)\dot\xi=\sum_j p_j e^{-|\xi-q_j|}u(q_j)
 +\alpha\sum_{i<j}p_ip_j\E_{ij}
 \bigl[K(\xi-q_i)-K(\xi-q_j)\bigr].
\]
The second term lies in $[0,\alpha]$ since $K$ is increasing, $|K|\le1$, and $2\sum_{i<j}p_ip_j\le1$. The first sum is at most $u(\xi)$, and its difference from $u(\xi)$ is bounded by $\sum_j p_j(1-u(q_j))=2\Delta$. Since $u(\xi)\ge1-4\Delta$, it follows that
\[
 1-\frac{2\Delta}{1-4\Delta}\le\dot\xi\le1+\frac{\alpha}{1-4\Delta}.
\]
\end{proof}

The remaining constructions are the moving boundary and the reference peakon. When we work without invariant other than $\sigma_1$, they determine a reference block for our estimates of $\sigma_2$ and the moments. We determine the range $c(t)<j\le r(t)$ as follows.

\paragraph*{The moving boundary index $r(t)$.}
Place the moving boundary at $\xi(t)+\rho$, where $\rho\ge3$. For the rest of this section, assume that
\[
  \sup_{0\le t\le\tau}\Delta(t)\le\frac{1}{32}.
\]
By Lemma~\ref{lem:center}, $\dot\xi(t)\ge13/14$. Whenever $q_j(t)\ge\xi(t)+\rho$,
\eqref{bfamilyODE} and~\eqref{eq:radius-two-concentration} give
\[
  \dot q_j(t)\le e^{2-\rho}+4\Delta(t)\le e^{-1}+\frac18<\frac12.
\]
It follows that
\[
  \frac{\dd}{\dd t}\bigl(q_j(t)-\xi(t)-\rho\bigr)
  \le \frac12-\frac{13}{14}\le-\frac13.
\]
Consequently, once the moving boundary overtakes a peakon, the peakon remains strictly to its left for the rest of the interval $[0,\tau]$.
Hence the index
\begin{equation}\label{eq:boundary-index}
  r(t):=\max\{j:q_j(t)\le\xi(t)+\rho\}
\end{equation}
is a nondecreasing, right-continuous step function.

In a frame moving with $\xi(t)+\rho$, peakons enter from the right. For each label $1\le j\le N$, define the entry time
\[
  t_j:=\inf\{t\in[0,\tau]:q_j(t)\le\xi(t)+\rho\},
  \qquad \inf\varnothing=\infty.
\]
Thus $t_j=0$ for $j\le r(0)$, and $t_j\le t$ if and only if $j\le r(t)$. We set
\[
  X(t):=\sum_{r(0)<j\le r(t)}p_j(t_j),
  \qquad
  \mu(t):=\sum_{j>r(t)}p_j(t).
\]

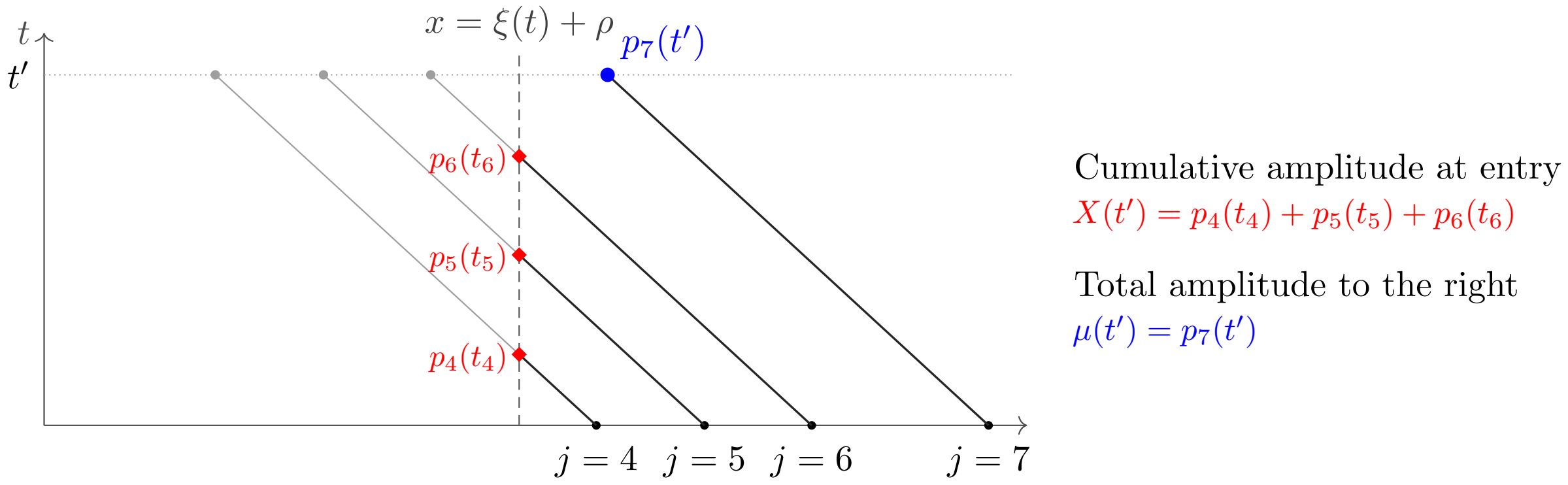
\begin{figure}[htbp]
  \centering
  \begingroup

\resizebox{\linewidth}{!}{%
\begin{tikzpicture}[
    x=0.92cm, y=0.82cm, font=\small,
    axis/.style={->, thin, black!70},
    boundary/.style={densely dashed, black!65},
    track/.style={semithick, black!85},
    past entry/.style={thin, black!38},
    panel/.style={anchor=west, inner sep=0pt, font=\small\bfseries}
  ]

  \def\xleft{2.05}
  \def\xboundary{7.10}
  \def\ystart{-6.90}
  \def\yend{-2.72}
  \def\travel{4.05}
  \draw[axis] (\xleft,\ystart) -- (\xleft,-2.22) node[left] {\(t\)};
  \draw[axis] (\xleft,\ystart) -- (12.5,\ystart);
  \node[left] at (\xleft,\yend) {\(t^{\prime}\)};
  \draw[thin,densely dotted,black!35] (\xleft,\yend) -- (12.35,\yend);
  \draw[boundary] (\xboundary,-2.49) node[above,black!75] {\(x=\xi(t)+\rho\)}
    -- (\xboundary,\ystart);

  \foreach \j/\xend in {4/3.87,5/5.02,6/6.16,7/8.04}{
    \pgfmathsetmacro{\xstart}{\xend+\travel}
    \fill (\xstart,\ystart) circle (1.2pt) node[below=2pt] {\(j=\j\)};
    \ifnum\j<7
      \pgfmathsetmacro{\yentry}{\ystart+(\yend-\ystart)*(\xstart-\xboundary)/\travel}
      \draw[track] (\xstart,\ystart) -- (\xboundary,\yentry);
      \draw[past entry] (\xboundary,\yentry) -- (\xend,\yend);
      \fill[black!38] (\xend,\yend) circle (1.3pt);
      \node[fill=red,rotate=45,inner sep=1.5pt] at (\xboundary,\yentry) {};
      \node[anchor=east,xshift=-3pt,yshift=-1pt,inner sep=0pt,scale=.86,text=red]
        at (\xboundary,\yentry) {\(p_{\j}(t_{\j})\)};
    \else
      \draw[track] (\xstart,\ystart) -- (\xend,\yend);
      \fill[blue] (\xend,\yend) circle (2pt)
        node[above right, text=blue] {\(p_7(t^{\prime})\)};
    \fi
  }
  \node[anchor=west] at (12.85,-3.85) {Cumulative amplitude at entry};
  \node[anchor=west,scale=.9,text=red] at (12.85,-4.39)
    {\(X(t^{\prime})=p_4(t_4)+p_5(t_5)+p_6(t_6)\)};
  \node[anchor=west] at (12.85,-5.25) {Total amplitude to the right};
  \node[anchor=west,scale=.9,text=blue] at (12.85,-5.78) {\(\mu(t^{\prime})=p_7(t^{\prime})\)};
\end{tikzpicture}%
}
\endgroup
  \caption{Peakons crossing the moving boundary $\xi(t)+\rho$ from the right.}
  \label{fig:block-entry}
\end{figure}

As illustrated in Figure~\ref{fig:block-entry}, each crossing at time $t_j>0$ decreases $\mu$ and increases $X$ by $p_j(t_j)$. Between crossings, $\mu$ changes only through the evolution of the amplitudes. Thus, for every $t\in[0,\tau]$,
\begin{equation}\label{eq:exterior-balance}
  \mu(t)=\mu(0)-X(t)
  +\int_0^t\sum_{j>r(v)}\dot p_j(v)\,\dd v.
\end{equation}

If, in addition,
\[
  \sup_{0\le t\le\tau}\Delta(t)
  \le \frac{1}{48\alpha}-\frac{e^{2-\rho}}{4},
\]
then
\begin{equation}\label{eq:entry-bound}
  X(t)+\mu(t)
  \le \frac{4}{(1-e^{2-\rho})^\alpha}\,\sigma_2(0)
  \qquad\text{for all }t\in[0,\tau].
\end{equation}
The proof of \eqref{eq:entry-bound} is given in Appendix~\ref{app:entry-bound}.

\paragraph*{The reference peakon index $c(t)$.}
Fix $0<\theta<1$ and suppose $\sup_{0\le t\le\tau}\Delta(t)\le(1-\theta)/8$. For each $1\le k\le r$, the ordering of the peakons gives
\[
 \left(\sum_{i\le k}p_i\right)M_k^{\mathrm R}\le\sigma_2,
 \qquad
 \left(\sum_{k\le j\le r}p_j\right)M_k^{\mathrm L}\le\sigma_2.
\]
For the right moment estimate, since
$\sum_{j>r(t)}p_j(t)\le 4\Delta(t)$, we have
\[
 \sum_{c(t)<j\le r(t)}p_j(t)<\theta
 \quad\Longrightarrow
 \sum_{i\le c(t)}p_i(t)
 \ge 1-\theta-4\Delta(t)
 \ge \frac{1-\theta}{2} \quad \Longrightarrow  M_{c(t)}^{\mathrm R}(t)\le \frac{2}{1-\theta}\,\sigma_2(t).
\]
For the left moment estimate, at $t=0$ and at every switch time $t$, we have
\begin{equation}\label{eq:left-moment-at-switch}
 \sum_{c(t)\le j\le r(t)}p_j(t)\ge\frac{\theta}{2}
 \quad\Longrightarrow\quad
 M_{c(t)}^{\mathrm L}(t)\le\frac{2}{\theta}\,\sigma_2(t).
\end{equation}

These estimates motivate the following construction.

\begin{construction}
\label{con:reference-peakon}
Set $T_0=0$. At each finite time $T_m$, choose the unique label
$c_m\le r(T_m)$ such that
\[
  \sum_{c_m<j\le r(T_m)}p_j(T_m)<\frac{\theta}{2}
  \le \sum_{c_m\le j\le r(T_m)}p_j(T_m).
\]
Define the next switching time by
\[
  T_{m+1}:=\inf\left\{t\in(T_m,\tau]:
  \sum_{c_m<j\le r(t)}p_j(t)\ge\theta\right\},
  \qquad \inf\varnothing=\infty.
\]
For $t\in[0,\tau]$ with $T_m\le t<T_{m+1}$, set $c(t)=c_m$.
\end{construction}

\begin{remark}
Since all amplitudes are positive and $\sum_{j\le r(T_m)}p_j(T_m)\ge 1-4\Delta(T_m)>\theta/2$,
the label $c_m$ exists and is unique. The right continuity gives $T_{m+1}>T_m$. At each finite switch time $T_{m+1}$, \( \sum_{c_m<j\le r(T_{m+1})}p_j(T_{m+1})\ge\theta\), so $c_{m+1}>c_m$.
Thus there are at most $N-1$ switches. At each finite switch time $T_{m+1}$, the ordering of the peakons gives
\[
  M_{c_{m+1}}^{\mathrm L}>M_{c_m}^{\mathrm L},
  \qquad
  M_{c_{m+1}}^{\mathrm R}<M_{c_m}^{\mathrm R}.
\]
\end{remark}

\section{Uniform moment estimates}

At each switch, the left moment increases and the right moment decreases. Between switches, the left moment is nonincreasing and the right moment is nondecreasing. In this section, we prove that both moments are bounded by a constant multiple of $\sigma_2(0)$.

Throughout this section, let $0<\theta<1$ and $\rho\ge3$, and assume that
\begin{equation}\label{eq:moment-smallness}
  \sup_{0\le t\le\tau}\Delta(t)
  \le\min\left\{\frac{1}{32},\,\frac{1-\theta}{8},\,
          \frac{1}{48\alpha}-\frac{e^{2-\rho}}{4}\right\}.
\end{equation}
The first two bounds ensure that the moving boundary and the reference peakon are well defined, and the third gives the entry estimate~\eqref{eq:entry-bound}.
Only the left moment estimate requires the additional condition
\begin{equation}\label{eq:left-smallness}
  \sup_{0\le t\le\tau}\Delta(t)\le\frac{\theta}{32}.
\end{equation}

\subsection{Right moment estimate}

\begin{proposition}[Right moment estimate]\label{prop:right}
For every $t\in[0,\tau]$,
\[
  M_{c(t)}^{\mathrm R}(t)\le C_{\alpha,\theta,\rho}\,\sigma_2(0).
\]
\end{proposition}

\begin{proof}
Fix $t\in[0,\tau]$ and set $c=c(t)$. Since $z^\alpha_{cj}(t)\le1$,
\[
 M_c^{\mathrm R}(t)
 \le \sum_{c<j\le r(t)}p_j(t)z^\alpha_{cj}(t)+\mu(t).
\]
If $r(t)=c$, the sum is empty and~\eqref{eq:entry-bound} gives the result. Otherwise, for every $0\le v<t$ with $r(v)>c$, we have $c(v)\le c<r(v)$ and
\[
 \sum_{c<j\le r(v)}p_j(v)\le\sum_{c(v)<j\le r(v)}p_j(v)<\theta.
\]
To apply Lemma~\ref{lem:growing-block}, we need a lower bound on
$\sum_{i\le c}p_i\E_{ic}$. Since $q_c\le\xi+\rho$, every $i\le c$
with $|q_i-\xi|\le2$ satisfies $q_c-q_i\le\rho+2$. Hence, with all
quantities evaluated at $v$,
\begin{equation}\label{eq:left-concentration-mass}
  \sum_{i\le c}p_i\E_{ic}
  \ge e^{-(\rho+2)}\sum_{\substack{i\le c\\|q_i-\xi|\le2}}p_i
  \ge e^{-(\rho+2)}(1-4\Delta-\theta)
  \ge \frac{1-\theta}{2}e^{-(\rho+2)}.
\end{equation}
This estimate holds for any $c\le r(v)$ such that
$\sum_{c<j\le r(v)}p_j(v)<\theta$. Since $c_0\le c$, we have $z_{cj}\le z_{c_0j}$ for $j>c$. Thus~\eqref{eq:growing-block} gives
\[
\begin{aligned}
  \sum_{c<j\le r(t)}p_j(t)z^\alpha_{cj}(t)
  &\lesssim_{\alpha,\theta,\rho}\sum_{c<j\le r(t)}p_j(t_j)z^\alpha_{cj}(t_j)\\
  &\le\sum_{c_0<j\le r(t)}p_j(t_j)z^\alpha_{c_0j}(t_j)
  \le M_{c_0}^{\mathrm R}(0)+X(t).
\end{aligned}
\]
The last inequality uses $t_j=0$ for $j\le r(0)$ and $z_{c_0j}\le1$ for $j>r(0)$. Adding $\mu(t)$ gives
\[
  M_{c(t)}^{\mathrm R}(t)
  \lesssim_{\alpha,\theta,\rho} M_{c_0}^{\mathrm R}(0)+X(t)+\mu(t).
\]

At $t=0$, Construction~\ref{con:reference-peakon} and~\eqref{eq:moment-smallness} give
$\sum_{i\le c_0}p_i(0)\ge 1-\theta/2-4\Delta(0)\ge 1/2$ and hence
\[
  \tfrac12 M_{c_0}^{\mathrm R}(0)
  \le \left(\sum_{i\le c_0}p_i(0)\right)M_{c_0}^{\mathrm R}(0)
  \le \sigma_2(0).
\]
Combining this with inequality~\eqref{eq:entry-bound} proves the proposition.
\end{proof}

\subsection{Left moment estimate}

We now impose the additional condition~\eqref{eq:left-smallness}. By Proposition~\ref{prop:left}, the left moment can increase only at a switch. At each switch time $T_m$, write $c=c_{m-1}$ and $c'=c_m$ for the old and new reference labels.
We first estimate the sum of $z_{cc'}^\alpha(T_m)$ over all switches. We then construct a modified left moment that is nonincreasing between switches and whose jump at $T_m$ is at most $C_{\alpha,\theta}z_{cc'}^\alpha(T_m)$.

The next lemma gives a lower bound on the total amplitude between successive reference labels at the earlier switching time.

\begin{lemma}\label{lem:consecutive-switches}
For every $m\ge1$ with $T_{m+1}\le\tau$,
\[
  \sum_{j=c_m}^{\min\{c_{m+1},r(T_m)\}}p_j(T_m)\ge\frac{\theta}{8}.
\]
\end{lemma}

\begin{proof}
If $c_{m+1}\ge r(T_m)$, the sum is at least $\theta/2$ by Construction~\ref{con:reference-peakon}.
Suppose now that $c_{m+1}<r(T_m)$ and that
\[
  \sum_{j=c_m}^{c_{m+1}}p_j(T_m)<\frac{\theta}{8}.
\]
Since $\sum_{j=c_m}^{r(T_m)}p_j(T_m)\ge\theta/2$, we have
$\sum_{i>c_{m+1}}p_i(T_m)>3\theta/8$.
At $T_{m+1}$, the switching rule gives
$\sum_{i>c_{m+1}}p_i(T_{m+1})<\theta/2+\mu(T_{m+1})\le5\theta/8$,
since $\mu\le4\Delta\le\theta/8$. By Lemma~\ref{lem:amplitude-transfer},
\[
  \frac{3\theta}{8}<\sum_{i>c_{m+1}}p_i(t)<\frac{5\theta}{8}
  \qquad (T_m\le t\le T_{m+1}).
\]
Writing $\E_{ik}=1-z_{ik}$ and using $\sum_{i\le c_{m+1}}p_i\ge3/8$ and $\Delta\le\theta/32$, we obtain
\[
  \frac{\dd}{\dd t}\log\left(\sum_{i>c_{m+1}}p_i\right)
  =\alpha\sum_{i\le c_{m+1}}p_i
   -\alpha\frac{\sum_{i\le c_{m+1}<k}p_ip_kz_{ik}}{\sum_{i>c_{m+1}}p_i}
  \ge\frac{\alpha}{2}\sum_{i\le c_{m+1}}p_i.
\]
For each $c_m\le j\le c_{m+1}$, it follows from~\eqref{bfamilyODE} that
\[
  \frac{\dot p_j}{p_j}\le\alpha\sum_{i\le c_{m+1}}p_i
  \le 2\frac{\dd}{\dd t}\log\left(\sum_{i>c_{m+1}}p_i\right).
\]
Integrating from $T_m$ to $T_{m+1}$ gives
\[
  p_j(T_{m+1})\le p_j(T_m)
  \left(\frac{\sum_{i>c_{m+1}}p_i(T_{m+1})}{\sum_{i>c_{m+1}}p_i(T_m)}\right)^2
  <\left(\frac53\right)^2p_j(T_m).
\]
Summing over $j$ yields
\[
  \sum_{j=c_m}^{c_{m+1}}p_j(T_{m+1})
  <\left(\frac53\right)^2\frac{\theta}{8}<\frac{\theta}{2}.
\]
This contradicts the switching rule, since at $T_{m+1}$ the sum over
$c_m<j\le r(T_{m+1})$ is at least $\theta$ and the sum over
$c_{m+1}<j\le r(T_{m+1})$ is less than $\theta/2$.
\end{proof}

\begin{lemma}[Cumulative switch estimate]\label{lem:cumulative-switch}
For $t\in[0,\tau]$, let $n$ be determined by $T_n\le t<T_{n+1}$. Then
\begin{equation}\label{eq:cumulative-switch}
 \sum_{m=1}^{n} z^\alpha_{c_{m-1},c_m}(T_m)
 \le C_{\alpha,\theta,\rho}\,\sigma_2(0).
\end{equation}
\end{lemma}

\begin{proof}
The case $n=0$ is immediate. Fix $1\le m\le n$ and write $T=T_m$, $c=c_{m-1}$ and $c'=c_m$.
For $m<n$, take $k=\min\{c_{m+1},r(T)\}$. For $m=n$, take $k=r(T)$.
By Lemma~\ref{lem:consecutive-switches} in the first case and Construction~\ref{con:reference-peakon} in the second,
\[
  \sum_{j=c'}^k p_j(T)\ge\frac{\theta}{8}.
\]
Since $z_{cj}$ is nondecreasing in $j>c$, we obtain
\[
  \frac{\theta}{8}z^\alpha_{cc'}(T)
  \le \sum_{j=c'}^k p_j(T)z^\alpha_{cj}(T)
  \le \sum_{c<j\le k}p_j(T)z^\alpha_{cj}(T).
\]
For $0\le v<T$ with $r(v)>c$, we have $c(v)\le c$, so
\[
  \sum_{c<j\le r(v)}p_j(v)\le\sum_{c(v)<j\le r(v)}p_j(v)<\theta.
\]
Thus~\eqref{eq:left-concentration-mass} holds whenever the block is nonempty. Truncating $r(v)$ at $k$ leaves the entry times $t_j$ unchanged for $j\le k$. Applying Lemma~\ref{lem:growing-block} with upper endpoint $\min\{r(v),k\}$ and using $c_0\le c$, we obtain
\[
  z^\alpha_{cc'}(T)\lesssim_{\alpha,\theta,\rho}
  \sum_{c<j\le k}p_j(t_j)z^\alpha_{c_0j}(t_j).
\]
For $m<n$ the labels in this sum lie in $(c_{m-1},c_{m+1}]$, and for $m=n$ they lie in $(c_{n-1},r(T_n)]$.
Since the reference labels are strictly increasing, intervals two or more switches apart are disjoint. Thus each label occurs at most twice. Summing over $m$ gives
\[
  \sum_{m=1}^{n}z^\alpha_{c_{m-1},c_m}(T_m)
  \lesssim_{\alpha,\theta,\rho}\sum_{c_0<j\le r(t)}p_j(t_j)z^\alpha_{c_0j}(t_j)\le M_{c_0}^{\mathrm R}(0)+X(t).
\]
The result follows from $M_{c_0}^{\mathrm R}(0)\le 2\sigma_2(0)$ and~\eqref{eq:entry-bound}.
\end{proof}

\begin{proposition}[Left moment estimate]\label{prop:uniform-left-moment}
For every $t\in[0,\tau]$,
\[
  M_{c(t)}^{\mathrm L}(t)\le C_{\alpha,\theta,\rho}\,\sigma_2(0).
\]
\end{proposition}

\begin{proof}
To account for a switch to the right, we move the reference point from $q_c$ to $q_c-\log(1-s)$, $0\le s<1$, keeping the labels $i\le c$ fixed. This replaces $z_{ic}$ by $1-(1-s)\E_{ic}=z_{ic}+s\E_{ic}$. We penalize the displacement and extend the expression to $s=1$ by continuity. For $0\le s\le1$, set
\[
 H_c(t,s):=\sum_{i\le c}p_i(t)
 \left[\bigl(z_{ic}(t)+s\E_{ic}(t)\bigr)^\alpha-2s^\alpha\right].
\]
We define the modified left moment by
\begin{equation}\label{eq:unified-left-moment}
 \mathcal W_c(t):=\max_{0\le s\le1}H_c(t,s).
\end{equation}
At $s=0$, we recover $H_c(t,0)=M_c^{\mathrm L}(t)$, so $\mathcal W_c\ge M_c^{\mathrm L}$.
For $0<\alpha\le1$, subadditivity gives
$H_c(t,s)\le M_c^{\mathrm L}(t)-s^\alpha\sum_{i\le c}p_i(t)$, so $\mathcal W_c=M_c^{\mathrm L}$.
For all $\alpha>0$ we use the elementary inequality
\[
 (x+y)^\alpha\le(1+\delta)x^\alpha+C_{\alpha,\delta}y^\alpha
 \qquad (x,y\ge0,\ \delta>0).
\]
Applying it with $x=s$, $y=z_{ic}$ and $\delta=1$, and using $\E_{ic}\le1$, gives
\[
 M_c^{\mathrm L}\le\mathcal W_c\le C_\alpha M_c^{\mathrm L}.
\]

\emph{Monotonicity for a fixed label.}
We claim that
\begin{equation}\label{eq:modified-left-monotonicity}
 \mathcal W_c(t_1)\le\mathcal W_c(t_0)
 \qquad (0\le t_0\le t_1\le\tau).
\end{equation}
For $0<\alpha\le1$ this follows from Proposition~\ref{prop:left}.
Suppose that $\alpha>1$ and set $\mathcal R_c:=\sum_{j>c}p_j\E_{cj}$.
For any $s_1\in[0,1]$, consider the characteristic $\dot s=s\mathcal R_c$ with $s(t_1)=s_1$. Then
\[
 s(t)=s_1\exp\left(-\int_t^{t_1}\mathcal R_c(v)\,\dd v\right)\in[0,1]
 \qquad(t_0\le t\le t_1).
\]
Along this characteristic, set $y_i=z_{ic}+s\E_{ic}$ for $i\le c$ and $y_i=0$ for $i>c$.
For $i\le c$, the terms with $j\le i$ in $\dot q_c-\dot q_i$ are nonpositive, while those with $j>c$ sum to $z_{ic}\mathcal R_c$. Thus
\[
 \dot q_c-\dot q_i\le\sum_{i<j\le c}p_j z_{ij}+z_{ic}\mathcal R_c.
\]
For $i<j\le c$, we have $\E_{ij}(y_i-y_j)=(1-s)\E_{ic}z_{ij}$, while $\E_{ij}=\E_{ic}\E_{cj}$ for $i\le c<j$. Hence, for $i\le c$,
\[
\begin{aligned}
 \dot y_i&=\E_{ic}\bigl[\dot s+(1-s)(\dot q_c-\dot q_i)\bigr]\\
 &\le (1-s)\E_{ic}\sum_{i<j\le c}p_jz_{ij}+\E_{ic}\mathcal R_c y_i
 =\sum_{j>i}p_j\E_{ij}(y_i-y_j).
\end{aligned}
\]
Pairing the terms in the amplitude equations and using $y_i\ge y_j\ge0$ for $i<j$ gives
\[
\begin{aligned}
 \frac1\alpha\frac{\dd}{\dd t}\sum_{i\le c}p_i y_i^\alpha
 &=\sum_{i\le c}p_i y_i^{\alpha-1}\dot y_i
   +\sum_{i<j}p_i p_j\E_{ij}(y_j^\alpha-y_i^\alpha)\\
 &\le\sum_{i<j}p_i p_j\E_{ij}y_j\bigl(y_j^{\alpha-1}-y_i^{\alpha-1}\bigr)\le0.
\end{aligned}
\]
Since $\dot s=s\mathcal R_c$ and $\sum_i p_i=1$, the factorization in~\eqref{eq:cut-flux} gives
\[
 \frac{\dd}{\dd t}\left(s^\alpha\sum_{i\le c}p_i\right)
 =\alpha\mathcal R_c s^\alpha\sum_{i\le c}p_i z_{ic}\ge0.
\]
Thus $H_c(t,s(t))$ is nonincreasing, and
\[
 H_c(t_1,s_1)\le H_c(t_0,s(t_0))\le\mathcal W_c(t_0).
\]
Maximizing over $s_1$ proves~\eqref{eq:modified-left-monotonicity}.

\emph{The jump at a switch.}
At $t=T_m$, put $h=z_{cc'}$ and $r=r(T_m)$. By Construction~\ref{con:reference-peakon},
\[
 \sum_{c<i\le c'}p_i=\sum_{c<i\le r}p_i-\sum_{c'<i\le r}p_i>\frac{\theta}{2}.
\]
For $s'\in[0,1]$, set $s=h+(1-h)s'$. The ordering of the peakons gives
\[
 z_{ic'}+s'\E_{ic'}=z_{ic}+s\E_{ic}\quad(i\le c),\qquad
 z_{ic'}+s'\E_{ic'}\le s\quad(c<i\le c').
\]
Since $s'\le s\le s'+h$ and $\sum_{i\le c'}p_i\le1$, we obtain
\[
\begin{aligned}
 H_{c'}(T_m,s')-H_c(T_m,s)
 &\le 2(s^\alpha-(s')^\alpha)\sum_{i\le c'}p_i-s^\alpha\sum_{c<i\le c'}p_i\\
 &\le (2-\theta/2)(s'+h)^\alpha-2(s')^\alpha
 \le C_{\alpha,\theta}h^\alpha.
\end{aligned}
\]
The last inequality follows from the power inequality above with $\delta=\theta/4$, since $(2-\theta/2)(1+\theta/4)\le2$. As $H_c(T_m,s)\le\mathcal W_c(T_m)$, maximizing over $s'$ gives
\begin{equation}\label{eq:modified-left-jump}
 \mathcal W_{c'}(T_m)-\mathcal W_c(T_m)
 \le C_{\alpha,\theta}z_{cc'}^\alpha(T_m).
\end{equation}

\emph{Summation over switches.}
For $T_n\le t<T_{n+1}$, combining~\eqref{eq:modified-left-monotonicity}
and~\eqref{eq:modified-left-jump} gives
\[
 M_{c(t)}^{\mathrm L}(t)\le\mathcal W_{c(t)}(t)
 \le C_\alpha M_{c_0}^{\mathrm L}(0)
   +C_{\alpha,\theta}\sum_{m=1}^n z^\alpha_{c_{m-1},c_m}(T_m).
\]
The result follows from~\eqref{eq:left-moment-at-switch} at $t=0$ and Lemma~\ref{lem:cumulative-switch}.
\end{proof}

\section{Orbital stability}\label{sec:orbital}

\subsection{Global spectral estimate}

\begin{theorem}[Global spectral estimate]\label{thm:global-spectral-estimate}
For every $\alpha>0$, there exists a constant $C_\alpha>0$ such that
every positive $N$-peakon solution satisfies
\[
  \sigma_2(t)\le C_\alpha\,\sigma_2(0)\qquad\text{for all }t\ge0,
\]
where $C_\alpha>0$ depends only on $\alpha$.
\end{theorem}

\begin{proof}
First suppose that $\sigma_1=1$. Fix $\theta\in(0,1)$ once and for all.
Choose $\rho=\rho(\alpha)\ge3$ so that $e^{2-\rho}<1/(12\alpha)$. Then choose $\varepsilon_\alpha>0$ sufficiently small that
$\sup_{0\le t\le\tau}\Delta(t)\le\varepsilon_\alpha$ implies both~\eqref{eq:moment-smallness} and~\eqref{eq:left-smallness}.
By Propositions~\ref{prop:right} and~\ref{prop:uniform-left-moment},
\[
  \sigma_2(t)\lesssim_\alpha M_{c(t)}^{\mathrm L}(t)+M_{c(t)}^{\mathrm R}(t)
  \le C_{\alpha,\theta,\rho}\,\sigma_2(0).
\]
Thus, for some $C_\alpha\ge1$ and every $\tau>0$,
\begin{equation}\label{eq:spectral-interval}
  \sup_{0\le t\le\tau}\Delta(t)\le\varepsilon_\alpha
  \quad\Longrightarrow\quad
  \sup_{0\le t\le\tau}\sigma_2(t)\le C_\alpha\,\sigma_2(0).
\end{equation}

Set $\beta=\max\{1,\alpha\}$. Under the normalization $\sigma_1=1$, we have
\begin{equation}\label{eq:delta-sigma}
  \Delta(t)^\beta\le\sigma_2(t)\le\Delta(t)^{\min\{1,\alpha\}}.
\end{equation}
Indeed, $0\le z_{ij}\le1$ gives $\Delta\le\sigma_2$ for $0<\alpha\le1$ and $\sigma_2\le\Delta$ for $\alpha\ge1$.
The other inequality in each case follows from Jensen's inequality for $x\mapsto x^\alpha$, with weight $p_ip_j$ at each $z_{ij}$ for $i<j$ and the remaining weight $1-\sum_{i<j}p_ip_j$ at zero.

Suppose first that $C_\alpha\sigma_2(0)<\varepsilon_\alpha^\beta$.
By~\eqref{eq:delta-sigma}, we have $\Delta(0)<\varepsilon_\alpha$.
If $\Delta$ reaches $\varepsilon_\alpha$ for the first time at $\tau>0$,
then~\eqref{eq:spectral-interval} gives
\[
 \varepsilon_\alpha^\beta=\Delta(\tau)^\beta
 \le\sigma_2(\tau)\le C_\alpha\sigma_2(0)<\varepsilon_\alpha^\beta,
\]
a contradiction. By continuity, $\Delta(t)<\varepsilon_\alpha$ for all $t\ge0$,
so~\eqref{eq:spectral-interval} applies for every $\tau>0$.

On the other hand, if $C_\alpha\sigma_2(0)\ge\varepsilon_\alpha^\beta$, then $0\le z_{ij}\le1$ and $\sum_j p_j=1$ give
\[
  \sigma_2(t)\le\sum_{i<j}p_i(t)p_j(t)\le\frac12
  \le \frac{C_\alpha}{2\varepsilon_\alpha^\beta}\,\sigma_2(0).
\]
Enlarging $C_\alpha$ if necessary gives the desired estimate in both cases.

Finally, for arbitrary $\sigma_1>0$, $\widehat p_j(s)=\sigma_1^{-1}p_j(s/\sigma_1)$ and $\widehat q_j(s)=q_j(s/\sigma_1)$
solve the same peakon system and satisfy $\sum_j\widehat p_j(s)=1$.
Applying the estimate for $\sigma_1=1$ to this solution at $s=\sigma_1 t$ gives
\[
  \sigma_2(t)=\sigma_1^2\widehat\sigma_2(\sigma_1 t)
  \le C_\alpha\sigma_1^2\widehat\sigma_2(0)=C_\alpha\sigma_2(0).
\]
\end{proof}

\subsection{Proof of the main theorem}

Write $\varphi_y=\varphi(\cdot-y)$ and, for $M>0$, set
\[
 d_M(f):=\inf_{y\in\R}\|f-M\varphi_y\|_{H^1},
 \qquad \gamma:=\tfrac12\min\{\alpha,1/\alpha\}.
\]
Since $(1-\partial_x^2)\varphi_y=2\delta_y$, we have
$\langle f,\varphi_y\rangle_{H^1}=2f(y)$ and $\|\varphi_y\|_{H^1}=\sqrt2$.
It follows that $|f(y)|\le\|f\|_{H^1}/\sqrt2$ and
\[
 \|f-M\varphi_y\|_{H^1}^2=\|f\|_{H^1}^2+2M^2-4Mf(y).
\]
Thus every maximizer of $f$ attains the infimum in $d_M(f)$.

\begin{lemma}\label{lem:orbital-at-mass}
Let $b>1$ and let $u$ be the global solution of~\eqref{eq:b-family-pde} with initial data $u_0\in Y_+$.
Set $m_0=(1-\partial_x^2)u_0$ and suppose that $M=\tfrac12 m_0(\R)>0$. Then
\begin{equation}\label{eq:orbital-at-mass}
 \sup_{t\ge0}d_M(u(t,\cdot))\le C_\alpha M^{1-\gamma}d_M(u_0)^\gamma,
\end{equation}
where $C_\alpha$ depends only on $\alpha$.
\end{lemma}

\begin{proof}
First suppose that $u$ is a positive $N$-peakon solution with $M=\sum_jp_j=1$.
Fix $t\ge0$ and write $f=u(t,\cdot)=\sum_jp_j(t)\varphi_{q_j(t)}$.
Since $\langle\varphi_{q_i},\varphi_{q_j}\rangle_{H^1}=2(1-z_{ij})$, we have
\[
 d_1(f)^2\le\sum_jp_j(t)\|f-\varphi_{q_j(t)}\|_{H^1}^2
 =2-\|f\|_{H^1}^2=4\Delta(t).
\]
The reverse triangle inequality gives $\sqrt2-\|f\|_{H^1}\le d_1(f)$. Hence
\[
 \tfrac14 d_1(f)^2\le\Delta(t)
 =\frac{(\sqrt2+\|f\|_{H^1})(\sqrt2-\|f\|_{H^1})}{4}
 \le\frac{d_1(f)}{\sqrt2}.
\]
Combining these inequalities with~\eqref{eq:delta-sigma} and Theorem~\ref{thm:global-spectral-estimate} gives, for $\beta=\max\{1,\alpha\}$,
\[
 d_1(u(t,\cdot))\le 2\sigma_2(t)^{1/(2\beta)}
 \lesssim_\alpha \Delta(0)^{\min\{1,\alpha\}/(2\beta)}
 \le d_1(u_0)^\gamma.
\]
For a positive multipeakon with arbitrary $M=\sum_jp_j>0$, apply the preceding estimate to $v(s,x)=M^{-1}u(s/M,x)$ at $s=Mt$. Since $d_M(f)=M d_1(f/M)$, we obtain
\[
 d_M(u(t,\cdot))=M d_1(v(Mt,\cdot))
 \le C_\alpha M d_1(u_0/M)^\gamma
 =C_\alpha M^{1-\gamma}d_M(u_0)^\gamma.
\]

For general $u_0\in Y_+$, we approximate $m_0$ by nonnegative atomic measures of the same mass.
Let $\mathcal P_n$ be a finite partition of $[-n,n]$ into disjoint intervals of length at most $1/n$. Choose $x_I\in I$ for each $I\in\mathcal P_n$ and set
\[
 m_{0,n}:=m_0((-\infty,-n))\,\delta_{-n}
 +\sum_{I\in\mathcal P_n}m_0(I)\,\delta_{x_I}
 +m_0((n,\infty))\,\delta_n.
\]
Then $m_{0,n}(\R)=m_0(\R)=2M$. Set $u_{0,n}=\tfrac12\varphi*m_{0,n}$. Since translations of $\varphi$ are continuous in both $W^{1,1}$ and $H^1$, and $m_0(\R\setminus[-n,n])\to0$, we have
\[
 u_{0,n}\longrightarrow u_0=\tfrac12\varphi*m_0
 \qquad\text{in }W^{1,1}\cap H^1.
\]
Each $u_{0,n}$ generates a positive multipeakon solution $u_n$.
Since $m_{0,n}(\R)=2M$ and $\|u_{0,n}\|_{H^1}\le\sqrt2 M$, the sequence $(u_{0,n})$ is bounded in $Y_+$.
By Proposition~2.2(2) of Molinet~\cite{Mol19}, for every $T>0$,
\[
 u_n\longrightarrow u\qquad\text{in }C([0,T];W^{1,1}\cap H^1).
\]
Since $|d_M(f)-d_M(g)|\le\|f-g\|_{H^1}$, we may pass to the limit in the estimate for $u_n$ on $[0,T]$.
The bound is independent of $T$, which proves~\eqref{eq:orbital-at-mass}.
\end{proof}

\begin{proof}[Proof of Theorem~\ref{thm:positive-momentum}]
Write $m(t)=(1-\partial_x^2)u(t,\cdot)$.
Suppose first that $a=0$. The momentum retains its sign and has conserved total mass, so $|m(t)|(\R)=|m_0|(\R)$. Since $u(t,\cdot)=\tfrac12\varphi*m(t)$, we have for every $t\ge0$
\[
 \|u(t,\cdot)\|_{H^1\cap L^1}
 \le \tfrac12\|\varphi\|_{H^1\cap L^1}\,|m_0|(\R)
 = (1+1/\sqrt{2})\|u_0\|_{L^1}.
\]
This gives the first assertion. The additional bound $|m_0|(\R)\le 2|a|=0$ forces $m_0=0$, hence $u\equiv0$.

If $a<0$, set $v(t,x)=-u(t,-x)$. The $b$-family equation is invariant under this transformation, and the initial momentum of $v$ is the reflection of $-m_0$, hence nonnegative and of mass $|m_0|(\R)$. The transformation preserves the $H^1$ and $L^1$ norms and sends $a\varphi(\cdot-x_*)$ to $|a|\varphi(\cdot+x_*)$. A maximizer $x_*$ of $|u(t,\cdot)|$ corresponds to a maximizer $-x_*$ of $v(t,\cdot)$. It therefore suffices to prove the result for $a>0$.

Assume now that $a>0$ and set $M=\tfrac12 m_0(\R)$.
By Proposition~2.2(1) of Molinet~\cite{Mol19}, $m(t)$ is nonnegative and $m(t)(\R)=2M$ for every $t\ge0$.
Since $u(t,\cdot)=\tfrac12\varphi*m(t)$ and $\varphi(x-z)\ge\varphi_y(x)\varphi(y-z)$, we have
\[
 u(t,x)\ge u(t,y)\varphi_y(x),\qquad
 \int_{\R}u(t,x)\,\dd x=2M.
\]
Consequently, for every $y\in\R$,
\[
\begin{aligned}
 \|u(t,\cdot)-a\varphi_y\|_{L^1}
 &\le 2\bigl(M-u(t,y)\bigr)+2|u(t,y)-a|\\
 &\le 2|M-a|+2\sqrt2\,\|u(t,\cdot)-a\varphi_y\|_{H^1}.
\end{aligned}
\]

Suppose that $\|u_0-a\varphi\|_{H^1\cap L^1}<\delta_0$ with $0<\delta_0<a$. Then
\[
 2|M-a|=\left|\int_{\R}(u_0-a\varphi)\,\dd x\right|
 \le\|u_0-a\varphi\|_{L^1}<\delta_0.
\]
Thus $0<M<3a/2$ and
\[
 d_M(u_0)\le\|u_0-a\varphi\|_{H^1}+\sqrt2\,|M-a|<\delta_0.
\]
For any maximizer $x_*$ of $u(t,\cdot)$, Lemma~\ref{lem:orbital-at-mass} gives
\[
 \|u(t,\cdot)-a\varphi_{x_*}\|_{H^1}
 \le d_M(u(t,\cdot))+\sqrt2\,|M-a|
 \le C_\alpha\left(\frac{3a}{2}\right)^{1-\gamma}\delta_0^\gamma+\frac{\delta_0}{\sqrt2}.
\]
Together with the $L^1$ estimate at $y=x_*$, this proves the first assertion upon choosing $\delta_0$ sufficiently small.

Finally, if $m_0(\R)\le2a$, then $u_0(0)\le M\le a$. Since $u_0\ge u_0(0)\varphi$, we obtain
\[
\begin{aligned}
 \|u_0-a\varphi\|_{L^1}
 &\le 2\bigl(M-u_0(0)\bigr)+2\bigl(a-u_0(0)\bigr)\\
 &\le 4\bigl(a-u_0(0)\bigr)\le 2\sqrt2\,\|u_0-a\varphi\|_{H^1}.
\end{aligned}
\]
Taking $\delta=\delta_0/(1+2\sqrt2)$, we see that $\|u_0-a\varphi\|_{H^1}<\delta$ implies
$\|u_0-a\varphi\|_{H^1\cap L^1}<\delta_0$. The first assertion therefore gives the same $H^1\cap L^1$ estimate under the weaker initial condition.
\end{proof}

\appendix
\stepcounter{section}
\section*{Appendix}
\addcontentsline{toc}{section}{Appendix}
\subsection{Identities for the peakon system}\label{app:moment-identities}

Label the peakons so that $q_1(t)<\cdots<q_N(t)$, and write
\[
  \E_{ij}:=e^{-|q_i-q_j|},\qquad
  \mathcal L_j:=\sum_{k<j}p_k\E_{kj},\qquad
  \mathcal R_j:=\sum_{k>j}p_k\E_{jk}.
\]
The peakon positions satisfy $\dot q_j(t)=u(t,q_j(t))$.

Lundmark~\cite[Eq.~(3.1)]{Lundmark07} identified the following two conserved quantities for the $b$-family peakon system.

\begin{proposition}\label{prop:conserved-endpoints}
For every positive $N$-peakon solution with $b>1$,
\[
 \sigma_1=\sum_{j=1}^{N}p_j,
 \qquad
 \sigma_N=\left(\prod_{j=1}^{N}p_j\right)
          \left(\prod_{j=1}^{N-1}z_{j,j+1}^{\alpha}\right)
\]
are conserved.
\end{proposition}

\begin{proof}
By peakon system \eqref{bfamilyODE}, $\dot p_j=\alpha p_j(\mathcal L_j-\mathcal R_j)$. Summing over $j$ gives $\dot\sigma_1=0$. For $1\le j<N$, split the velocity sums for $\dot q_{j+1}-\dot q_j$ at the gap between $q_j$ and $q_{j+1}$. Since $\E_{j,j+1}(p_{j+1}+\mathcal R_{j+1})=\mathcal R_j$ and $\E_{j,j+1}(p_j+\mathcal L_j)=\mathcal L_{j+1}$, we obtain
\[
\begin{aligned}
 \frac{\dd}{\dd t}\log z_{j,j+1}
 &=\frac{\E_{j,j+1}}{z_{j,j+1}}(\dot q_{j+1}-\dot q_j)\\
 &=\E_{j,j+1}(p_{j+1}+\mathcal R_{j+1}-p_j-\mathcal L_j)
 =\mathcal R_j-\mathcal L_{j+1}.
\end{aligned}
\]
Taking the logarithmic derivative of the product for $\sigma_N$ now gives
\[
 \frac{\dd}{\dd t}\log\sigma_N
 =\alpha\sum_{j=1}^{N}(\mathcal L_j-\mathcal R_j)
  +\alpha\sum_{j=1}^{N-1}(\mathcal R_j-\mathcal L_{j+1})
 =\alpha(\mathcal L_1-\mathcal R_N)=0.
\]
\end{proof}

\subsection{Right moment estimates on blocks of labels}

We next estimate the growth rate of the right moment over a fixed block of labels $c<j\le r$.

\begin{lemma}\label{lem:block}
For every $\alpha>0$ and all fixed labels $1\le c<r\le N$,
\begin{equation}\label{eq:block}
 \frac{\dd}{\dd t}\sum_{c<j\le r}p_j z_{cj}^{\alpha}
 \le
 \alpha\max\{1,\alpha\}
 \left(\sum_{c<j\le r}p_j \E_{cj}\right)
 \left(\sum_{c<j\le r}p_j z_{cj}^{\alpha}\right).
\end{equation}
For $r=N$, the derivative on the left is nonnegative.
\end{lemma}

\begin{proof}
For $j>c$, $\dot z_{cj}=\E_{cj}(\dot q_j-\dot q_c)$ by~\eqref{bfamilyODE}.
For $i\le c$, the identity $\E_{ij}=\E_{ic}\E_{cj}$ makes the contributions of $p_i$ to $\frac{\dd}{\dd t}(p_jz_{cj}^\alpha)$ cancel. Splitting the remaining terms at $j$ gives
\[
\begin{aligned}
 \frac{1}{\alpha p_j}\frac{\dd}{\dd t}(p_jz_{cj}^\alpha)
 ={}&p_j\E_{cj}z_{cj}^\alpha
 +\sum_{c<i<j}p_i\E_{ij}z_{ci}(2-z_{ci})z_{cj}^{\alpha-1}
 -z_{cj}^{\alpha+1}\sum_{i>j}p_i\E_{ji}.
\end{aligned}
\]
In the sum over $c<j\le r$, all terms with $i>r$ are nonpositive.
For an internal pair $c<i<j\le r$, set $h:=z_{ci}/z_{cj}$ and $C_\alpha:=\max\{1,\alpha\}$. Its coefficient after factoring out $\alpha p_ip_j$ is
\[
\begin{aligned}
 \E_{ij}\bigl[z_{ci}(2-z_{ci})z_{cj}^{\alpha-1}-z_{ci}^{\alpha+1}\bigr]
 &=\E_{cj}z_{ci}^\alpha+\E_{ij}z_{cj}^\alpha
   \bigl[h\E_{ci}+h-h^\alpha\bigr]\\
 &\le \E_{cj}z_{ci}^\alpha+C_\alpha\E_{ci}z_{cj}^\alpha.
\end{aligned}
\]
Indeed, $z_{ci}\le h\le1$ and $h-h^\alpha\le(C_\alpha-1)(1-h)$, by convexity when $\alpha>1$ and by $h^\alpha\ge h$ otherwise. Thus the bracket is at most $C_\alpha\E_{ci}$.
Summing over pairs and adding the diagonal terms $\alpha p_j^2\E_{cj}z_{cj}^\alpha$ gives~\eqref{eq:block}.

When $r=N$, there are no terms with $i>r$. The diagonal terms are nonnegative, and so is each pair contribution, since $0<z_{ci}<z_{cj}<1$ implies
\[
  (2-z_{ci})z_{cj}^{\alpha-1}\ge z_{cj}^{\alpha}\ge z_{ci}^{\alpha}.
\]
\end{proof}

\begin{proof}[Proof of Proposition~\ref{prop:left}]
Lemma~\ref{lem:block} with $r=N$ gives $\dot M_c^{\mathrm R}\ge0$ for $c<N$, and $M_N^{\mathrm R}=0$.
For any $T>0$, the reflected solution
\[
  \widetilde q_j(t)=-q_{N+1-j}(T-t),\qquad
  \widetilde p_j(t)=p_{N+1-j}(T-t)\qquad(0\le t\le T)
\]
satisfies~\eqref{bfamilyODE} and $\widetilde M_{N+1-c}^{\mathrm R}(t)=M_c^{\mathrm L}(T-t)$.
Thus $M_c^{\mathrm L}$ is nonincreasing.
\end{proof}

\begin{lemma}[Right moment estimate for a moving endpoint]\label{lem:growing-block}
Consider a positive $N$-peakon solution with $\sigma_1=1$.
Fix $T\ge0$ and a label $1\le c<N$. Let
$r:[0,T]\to\{1,\ldots,N\}$ be a nondecreasing, right-continuous step function.
For $j\le r(T)$, set
\[
  t_j:=\min\{t\in[0,T]:j\le r(t)\}.
\]
If $p_c+\mathcal L_c\ge\lambda>0$ whenever $0\le t<T$ and $r(t)>c$, then
\begin{equation}\label{eq:growing-block}
  \sum_{c<j\le r(T)}p_j(T)z^\alpha_{cj}(T)
  \le e^{\max\{1,\alpha\}/\lambda}
  \sum_{c<j\le r(T)}p_j(t_j)z^\alpha_{cj}(t_j).
\end{equation}
\end{lemma}

\begin{proof}
For $0\le t<T$, \eqref{eq:cut-flux} and the lower bound on $p_c+\mathcal L_c$ give
\[
  \frac{\dd}{\dd t}\sum_{j>c}p_j
  \ge\alpha\lambda\sum_{c<j\le r(t)}p_j\E_{cj}.
\]
The sum on the right vanishes when $r(t)\le c$. Since $0\le\sum_{j>c}p_j\le1$, integration yields
\[
  \alpha\int_0^T\sum_{c<j\le r(v)}p_j(v)\E_{cj}(v)\,\dd v\le\lambda^{-1}.
\]
Between jumps of $r$, the block moment satisfies~\eqref{eq:block} whenever the block is nonempty and vanishes otherwise. Each label $c<j\le r(T)$ contributes exactly $p_j(t_j)z^\alpha_{cj}(t_j)$ when it enters the block. This term belongs to the initial block moment if $t_j=0$ and to the jump at $t_j$ otherwise. Applying Gronwall's inequality on successive intervals multiplies each contribution by at most $e^{\max\{1,\alpha\}/\lambda}$. Summing over the labels gives~\eqref{eq:growing-block}.
\end{proof}

\subsection{Proof of the entry estimate}\label{app:entry-bound}

To prove \eqref{eq:entry-bound}, set $d_j:=|q_j-\xi-\rho|$ and
$\Phi:=\sum_{j>r}p_j e^{-d_j}$. Since $\rho\ge3$, inequality~\eqref{eq:radius-two-concentration}
gives $\mu\le4\Delta$. For $i\le r<j$, we have
\[
\E_{ij}=e^{-d_i}e^{-d_j},
\]
with $e^{-d_i}\le e^{2-\rho}$ when
$|q_i-\xi|\le2$ and $e^{-d_i}\le1$ otherwise. It follows that
\begin{equation}\label{eq:Phi}
     \sum_{j>r}\dot p_j
 \le \alpha\bigl(e^{2-\rho}+4\Delta\bigr) \sum_{j>r}p_j e^{-d_j}
  \le \tfrac1{12}\Phi.
\end{equation}
Between entries, for $j>r$ we have $\dot d_j\le-1/3$ and, by~\eqref{bfamilyODE},
\[
  \dot p_j\ge-\alpha p_j\sum_{k>j}p_k\ge-\alpha\mu p_j.
\]
Since $\alpha\mu\le4\alpha\Delta\le1/12$, it follows that
\[
  \dot\Phi\ge(1/3-\alpha\mu)\Phi\ge\tfrac14\Phi.
\]
As $X$ is constant between entries, \eqref{eq:exterior-balance} and~\eqref{eq:Phi} give
$2\dot\mu\le\Phi/6\le\dot\Phi$. At each entry, $\mu$ and $\Phi$
both decrease by the entering amplitude, while $X$ increases by the same amount.
Thus $2\mu-\Phi+X$ is continuous and nonincreasing. Since $\Phi\le\mu$ and $X(0)=0$,
\[
  \mu(t)+X(t)\le 2\mu(t)-\Phi(t)+X(t)
  \le 2\mu(0)-\Phi(0)\le 2\mu(0).
\]
Finally, at $t=0$ we have
\[
  \sigma_2(0)
  \ge \sum_{\substack{|q_i-\xi|\le2\\ j>r}}
       p_i p_j z^\alpha_{ij} \ge (1-e^{2-\rho})^\alpha
       \left(\sum_{|q_i-\xi|\le2}p_i\right)\mu(0) \ge \tfrac12(1-e^{2-\rho})^\alpha\mu(0).
\]

\section*{Acknowledgments}
The authors thank Dr.~Vesselin Vatchev for helpful discussions. The work of Yonghong Chen is supported by the Presidential Research Fellowship of the College of Sciences at The University of Texas Rio Grande Valley.

\section*{AI methodology}

The authors used ChatGPT Astra and Claude Opus to carry out extensive numerical experiments. The strategy of controlling $\sigma_2$ by one-sided moments grew out of these experiments. Claude suggested the estimate in Lemma~\ref{lem:block}, the cumulative switch estimate~\eqref{eq:cumulative-switch}, and an earlier modified left moment for $\alpha>1$. ChatGPT suggested a new modified left moment~\eqref{eq:unified-left-moment}
that yields a unified proof of the left moment estimate for all $\alpha>0$. The AI tools were also used to draw figures in TikZ, collect references, and polish the language.

\end{document}